\documentclass[journal,10pt]{IEEEtran}
\usepackage{tgtermes}
\usepackage{amsmath,amssymb,amsthm,mathtools,xcolor}
\usepackage{tikz}
\usepackage[colorlinks=true,linkcolor=blue!45!black,citecolor=blue!45!black,urlcolor=blue!45!black]{hyperref}
\newtheorem{theorem}{Theorem}[section]
\newtheorem{lemma}[theorem]{Lemma}
\newtheorem{proposition}[theorem]{Proposition}
\newtheorem{corollary}[theorem]{Corollary}

\newcommand{\R}{\mathbb R}
\newcommand{\Z}{\mathbb Z}

\hypersetup{pdftitle={Sharp Ghost Bounds for Three-Receiver Bearing-Only Localisation},pdfauthor={Alex Newcombe and Samuel Drake}}
\title{Sharp Ghost Bounds for Three-Receiver Bearing-Only Localisation}
\author{Alex Newcombe and Samuel Drake,~\IEEEmembership{Senior Member,~IEEE}%
\thanks{Corresponding author: Alex Newcombe.}%
\thanks{\raggedright The authors are with the College of Science and Engineering, Flinders~University, Adelaide, SA 5001, Australia (e-mail: alex.newcombe@flinders.edu.au).}}
\begin{document}
\maketitle
\begin{abstract}
Three bearing-only receivers can produce spurious candidate locations, called ghosts, when they observe multiple targets in the plane. We consider a single snapshot in which each receiver measures an exact bearing to every target, but the measurements are unlabelled. We prove that when there are three sensors, the maximum number of candidate locations, including the targets and ghosts, is $3h^2-h$ for $n=2h$ and $3h^2+3h+1$ for $n=2h+1$. The even case proves a conjecture of Andrijich and Caccetta. Our method uses a geometric reduction that maps candidate locations into a zero-sum set, where the physical targets correspond to a perfect matching of the set. A bound on antichains with a fractional perfect matching then gives the required upper bound.
\end{abstract}
\begin{IEEEkeywords}
Angle of arrival, bearing-only localisation, data association, ghost targets, perfect matching.
\end{IEEEkeywords}

\section{Introduction}
Consider three known-position passive RF receivers, each reporting the bearings it measures at the same time instant. If the reports do not identify the transmitters, the localisation system must determine which three bearings, one from each receiver, came from the same transmitter. We study this association problem in the ideal case where every receiver detects every transmitter and reports a distinct, exact bearing for each one.

We model each bearing measurement as forward ray in the plane from the receiver through the target. A point that lies on a measured ray from each receiver is a \emph{candidate}. When the bearings are unlabelled across receivers, rays from different targets can meet at a candidate distinct from the physical targets. Such a candidate is a \emph{ghost}. We ask how many ghosts can occur when three receivers observe \(n\) targets.

Bishop and Pathirana~\cite{BishopPathirana} studied ghost elimination in bearing-only emitter localisation. They gave an an ideal-model bound on the number of measurements needed for ghost elimination. The present contribution fixes three receivers and bounds the number of ghost locations. Andrijich and Caccetta~\cite{AC} gave the corresponding upper bound $\lceil3n^2/4\rceil$ on the number of candidates for three forward-looking sensors. For even $n$, they conjectured the sharper upper bound $3n^2/4-n/2$. We resolve this problem by determining the even case and the matching lower bound for the odd case. Other related research is by Boyer, Horn, and Lopez~\cite{BoyerHornLopez} who studied extremal properties for planar ray sensors in a barrier-coverage model.

Let $P_1,P_2,P_3$ be distinct sensors and let $T_1,\ldots,T_n$ be distinct targets in $\R^2$, each distinct from the sensors. We assume that every sensor observes every target, so the measured forward ray from $P_i$ through $T_j$ is
\[
 \rho_{ij}=\{P_i+\lambda(T_j-P_i):\lambda>0\}.
\]
The \emph{supporting line} of a ray is the full line containing it. A \emph{baseline} is the full line through two sensors. We call a configuration \emph{admissible} if no target lies on a baseline and the supporting lines of the measured rays at each sensor are distinct. Let $f_{\mathrm{ray}}(3,n)$ denote the maximum number of candidates over all admissible configurations.

\begin{theorem}\label{thm:geometric}
For every positive integer \(n\), \(f_{\mathrm{ray}}(3,n)=F(n)\), where
\[
 F(n)=
 \begin{cases}
  3h^2-h,&n=2h,\\
  3h^2+3h+1,&n=2h+1.
 \end{cases}
\]
\end{theorem}

\begin{figure}[!t]
\centering
\begin{tikzpicture}[scale=.83,ray/.style={line width=.5pt,opacity=.55}]
 \tikzset{pics/ghost/.style={code={
   \filldraw[fill=white,draw=black,line width=.48pt,line join=round]
     (-2.45pt,-2.25pt) -- (-2.45pt,.05pt)
     .. controls (-2.45pt,1.48pt) and (-1.36pt,2.55pt) .. (0pt,2.55pt)
     .. controls (1.36pt,2.55pt) and (2.45pt,1.48pt) .. (2.45pt,.05pt)
     -- (2.45pt,-2.25pt)
     .. controls (1.85pt,-2.48pt) and (1.36pt,-2pt) .. (.9pt,-1.48pt)
     .. controls (.39pt,-2.54pt) and (-.39pt,-2.54pt) .. (-.9pt,-1.48pt)
     .. controls (-1.36pt,-2pt) and (-1.85pt,-2.48pt) .. (-2.45pt,-2.25pt)
     -- cycle;
   \fill[black] (-.8pt,.55pt) circle[radius=.5pt]
     (.8pt,.55pt) circle[radius=.5pt];
 }}}
 \coordinate (P1) at (0,0);
 \coordinate (P2) at (9,0);
 \coordinate (P3) at (4.5,6.75);
 \draw[gray!70,densely dashed] (P1)--(P2)--(P3)--cycle;

 % scaled by log 2
 \foreach \ratio in {0.25,0.5,1,2,4,8}
   \draw[ray,blue!70!black] (P1)--(barycentric cs:P2=\ratio,P3=1);
 \foreach \ratio in {0.125,0.25,0.5,2,4,8}
   \draw[ray,teal!70!black] (P2)--(barycentric cs:P1=\ratio,P3=1);
 \foreach \ratio in {0.125,0.25,0.5,1,2,4}
   \draw[ray,orange!75!black] (P3)--(barycentric cs:P1=\ratio,P2=1);

 \foreach \xweight/\yweight in {0.5/0.25,0.25/0.5,0.125/1,8/2,4/4,2/8}
   \fill (barycentric cs:P1=\xweight,P2=\yweight,P3=1)
     circle[radius=2.1pt];
 \foreach \xweight/\yweight in {
   0.25/0.25,0.125/0.25,
   2/0.5,0.5/0.5,0.125/0.5,
   4/1,2/1,0.5/1,0.25/1,
   4/2,2/2,0.5/2,0.25/2,
   8/4,2/4,0.5/4,
   8/8,4/8}
   \pic at (barycentric cs:P1=\xweight,P2=\yweight,P3=1) {ghost};

 \foreach \sensor in {P1,P2,P3}
   \node[fill=black,inner sep=0pt,minimum size=4pt] at (\sensor) {};
 \node[below left] at (P1) {\(P_1\)};
 \node[below right] at (P2) {\(P_2\)};
 \node[above] at (P3) {\(P_3\)};
\end{tikzpicture}
\caption{An attaining configuration for six targets. Filled circles mark the six physical targets and ghosties mark the eighteen ghosts. The ray directions are obtained from the sets in Proposition~\ref{prop:construction} by the construction in Proposition~\ref{prop:realisation}.}
\label{fig:optimal-configuration}
\end{figure}
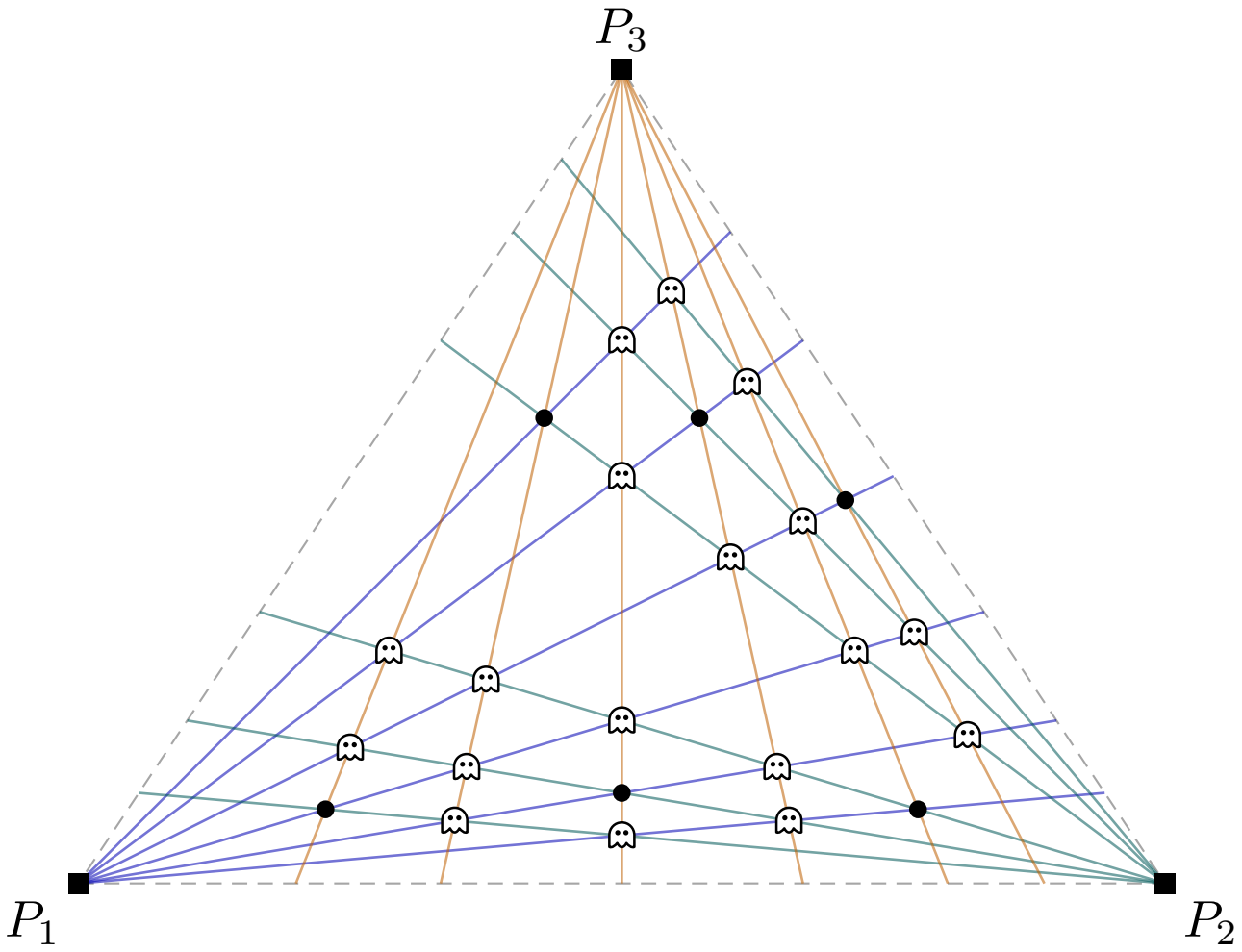

The maximum number of ghosts is \(F(n)-n\), and the upper bound applies with unrestricted receiver apertures. For any fixed noncollinear receiver positions, this maximum is attained by targets strictly inside the receiver triangle. The measured rays at each receiver then fit within the interior angle at that vertex, which is less than \(180^\circ\). Figure~\ref{fig:optimal-configuration} shows a configuration attaining the bound for \(n=6\).

A candidate is a feasible triple of bearings. A complete assignment selects six triples, using each measured bearing at each receiver once, so it is a perfect matching. With the 24 candidate locations fixed in Fig.~\ref{fig:optimal-configuration}, it can be checked that there are six possible assignments of the targets such that every measured bearing is assigned to exactly one target. Moreover, there are two candidates that do not occur in any valid assignments. So, in the language of \cite{BishopPathirana}, enforcing a complete assignment here eliminates two of the 18 ghost locations.

The rest of the paper is organised as follows. Section~\ref{sec:geometry} converts the problem into an additive combinatorial formulation. Section~\ref{sec:grid} proves a bound for grid antichains with a fractional perfect matching. Section~\ref{sec:sharpness} constructs zero-sum supports that correspond to admissible configurations attaining the bound. Finally, Section~\ref{sec:final} completes the proof of Theorem~\ref{thm:geometric}.

\section{Geometric reduction}\label{sec:geometry}
For three finite real sets $U,V,W$, their \emph{zero-sum support} is
\[
 E_0(U,V,W)=\{(u,v,w)\in U\times V\times W:u+v+w=0\}.
\]
A \emph{perfect matching} of \(E_0(U,V,W)\) is a subset of its triples in which each \(u\in U\) appears exactly once as a first entry, each \(v\in V\) exactly once as a second entry, and each \(w\in W\) exactly once as a third entry.

\begin{proposition}\label{prop:reduction}
For any admissible configuration, there is an injective mapping of the candidates into a zero-sum support on three real $n$-element sets. The triples corresponding to the physical targets form a perfect matching of the zero-sum support.
\end{proposition}
\begin{proof}
Let \(\rho_{ij}\) denote the rays from sensor \(i\) through target \(j\). Then each candidate has a unique label $(a,b,c)$ that can be assigned from its rays $\rho_{1a},\rho_{2b},\rho_{3c}$. Observe that supporting lines from distinct sensors cannot coincide, since a common line would be a baseline containing a target. A candidate also avoids every baseline, since this would also put a target on a baseline.

First suppose the sensors are noncollinear. Use barycentric coordinates relative to the sensor triangle.\footnote{The barycentric coordinates of a point \(Q\) are the unique real numbers \(x,y,z\) such that \(Q=xP_1+yP_2+zP_3\) and \(x+y+z=1\).} Write $(x_j,y_j,z_j)$ for the barycentric coordinates of target $T_j$. The three baselines are the lines $x=0$, $y=0$, and $z=0$, so all three coordinates of each target are nonzero.

Define $g(r)=\log|r|+K\operatorname{sgn}r$ for $r\ne0$ and a constant $K>0$ so that $\bigl|\log|r|\bigr|<K$ holds for every $r\in\{y_j/z_j,z_j/x_j,x_j/y_j:1\le j\le n\}$. Then, we assign real values $u_j,v_j,w_j$ to rays $\rho_{1j},\rho_{2j},\rho_{3j}$, respectively, by
\[
 \begin{aligned}
  u_j&=g(y_j)-g(z_j),\\
  v_j&=g(z_j)-g(x_j),\\
  w_j&=g(x_j)-g(y_j),
 \end{aligned}
\]
and note that \(u_j+v_j+w_j = 0\) for each target $j$.

For the rays from $P_1$, we have $u_j=\log|y_j/z_j|+K(\operatorname{sgn}y_j-\operatorname{sgn}z_j)$. By the choice of $K$, the three possible sign differences $-2,0,2$ place $u_j$ in disjoint intervals, so $u_j$ encodes the sign and magnitude of $y_j/z_j$. Two targets with the same value would have the same ratio and hence the same supporting line at $P_1$. Thus $u_1,\ldots,u_n$ are distinct. The same argument gives distinct values $v_1,\ldots,v_n$ at $P_2$ and $w_1,\ldots,w_n$ at $P_3$.

Let \(C\) be a candidate with label \((a,b,c)\) and barycentric coordinates \((X,Y,Z)\). Since \(C\) lies on \(\rho_{1a}\), it has the form \(C=P_1+\lambda_1(T_a-P_1)\) for some \(\lambda_1>0\). Taking the second and third barycentric coordinates, and applying the same argument at \(P_2\) and \(P_3\), gives
\[
 \begin{aligned}
  (Y,Z)&=\lambda_1(y_a,z_a),\\
  (Z,X)&=\lambda_2(z_b,x_b),\\
  (X,Y)&=\lambda_3(x_c,y_c), \qquad \lambda_i>0.
 \end{aligned}
\]
Since $g(\lambda r)=\log\lambda+g(r)$ for $\lambda>0$, the values $u_a,v_b,w_c$ are $g(Y)-g(Z)$, $g(Z)-g(X)$ and $g(X)-g(Y)$, respectively. They sum to zero.

Now suppose the sensors are collinear. Relabel them if necessary and choose coordinates with $P_i=(s_i,0)$ and $s_1<s_2<s_3$. For $T_j=(x_j,y_j)$ put $t_{ij}=(x_j-s_i)/y_j$. The baseline condition gives $y_j\ne0$, and for each $i$ the $t_{ij}$ are distinct because they determine the supporting lines $x-s_i=t_{ij}y$. At a candidate $(X,Y)$ with label $(a,b,c)$ those line equations imply
\[
 (s_3-s_2)t_{1a}-(s_3-s_1)t_{2b}+(s_2-s_1)t_{3c}=0.
\]
Assign $u_j=(s_3-s_2)t_{1j}$, $v_j=-(s_3-s_1)t_{2j}$ and $w_j=(s_2-s_1)t_{3j}$ to $\rho_{1j},\rho_{2j},\rho_{3j}$, respectively. The coefficients are nonzero, so at each sensor the assigned values are distinct, and $u_a+v_b+w_c=0$ for each candidate with label $(a,b,c)$.

In either case, let $U,V,W$ be the sets of values assigned to the measured rays at $P_1,P_2,P_3$, respectively. The map of the candidates $C\mapsto (u_a,v_b,w_c)$ is injective because the assigned values are distinct at each sensor and the label $(a,b,c)$ determines the candidate. The triples $(u_j,v_j,w_j)$ corresponding to the physical targets form a perfect matching of $E_0(U,V,W)$.
\end{proof}

\begin{proposition}\label{prop:realisation}
Fix any three noncollinear sensor positions. Let \(U,V,W\) be three real \(n\)-element sets and fix a perfect matching in \(E_0(U,V,W)\). There is an admissible configuration with these sensor positions in which the candidates are in bijection with the triples in \(E_0(U,V,W)\) and the targets correspond to the perfect matching. All targets lie strictly inside the sensor triangle.
\end{proposition}
\begin{proof}
Let \(P_1,P_2,P_3\) be the fixed positions and use barycentric coordinates \((x,y,z)\) relative to their triangle. For \(u\in U\), draw the forward ray from \(P_1\) through the point \((0,e^u,1)/(1+e^u)\) on the opposite side. Along this ray, \((y,z)\) ranges over the positive multiples of \((e^u,1)\), so its points are exactly those with \(y=e^u z\) and \(z>0\). The same construction at \(P_2\) and \(P_3\) gives the rays \(z=e^v x\), \(x>0\) for \(v\in V\), and \(x=e^w y\), \(y>0\) for \(w\in W\).

Solving \(y=e^u z\) and \(x=e^{-v}z\) with \(x+y+z=1\) gives the unique intersection of the rays for \(u\) and \(v\)
\[
 (x,y,z)=\frac{(e^{-v},\,e^u,\,1)}{e^{-v}+e^u+1}.
\]
The positive coordinates put this point inside the triangle. It lies on the ray for \(w\) exactly when \(e^w=x/y=e^{-u-v}\), or \(u+v+w=0\). Therefore, these common intersection points are in bijection with \(E_0(U,V,W)\). Take the intersections for the fixed perfect matching as targets.
\end{proof}

\section{Antichains with a fractional perfect matching}\label{sec:grid}

We now introduce the notions of chains and antichains needed for the upcoming grid arguments. Most of the terminology is standard and can be found in Stanley~\cite[Section~3.1]{book}.

Proposition~\ref{prop:reduction} assigns a real number to each measured ray and a triple of these values to each candidate. At each sensor, label the \(n\) values in increasing order by \([n]=\{1,\ldots,n\}\). The possible triples of labels form the Cartesian product \([n]^3\). We use the \emph{coordinatewise order}, in which \(p\le q\) means \(p_i\le q_i\) for each \(i=1,2,3\). Points \(p,q\) are comparable if \(p\le q\) or \(q\le p\). A \emph{chain} is a set of pairwise comparable points. For example, fixing two coordinates and varying the third gives a chain. An \emph{antichain} is a set in which distinct points are incomparable.

The \emph{rank} \(r(p)\) of a point is the sum of its coordinate labels. The points of a given rank form a \emph{level} and are an antichain. The \emph{middle levels} are the levels whose ranks are closest to the midpoint between the minimum and maximum ranks. In \([n]^3\) the minimum and maximum ranks are \(3\) and \(3n\), so the midpoint is \(3(n+1)/2\), so for \(n\) even, there are two middle levels.

Increasing one coordinate by one within the grid is a unit step to an upper neighbour. A chain is \emph{symmetric} if consecutive points differ by a unit step and its first and last ranks sum to the minimum rank plus the maximum rank of the grid. A symmetric chain decomposition partitions the grid into symmetric chains. For example, in \(\{1,2\}^2\) the chain \((1,1)<(1,2)<(2,2)\) and the singleton \(\{(2,1)\}\) form such a decomposition. The singleton is symmetric because its two endpoint ranks are both \(3\). An antichain meets each chain at most once.

A \emph{slice} consists of all grid points for which a specified coordinate has a specified value. For a set \(E\), its \emph{upper shadow} on a given level consists of the points \(q\) of that level with \(p\le q\) for some \(p\in E\). The \emph{lower shadow} uses \(q\le p\) instead. When \(E\) itself lies in one level, write \(\partial E\) for its upper shadow on the next level.

Let \(\mathcal F\) be any subset of \([n]^3\). A perfect matching of \(\mathcal F\) is a subset that contains exactly one point in every slice of the grid. A \emph{fractional perfect matching} on \(\mathcal F\) assigns weights \(\omega_p\ge0\) to its points with total weight summing to one for every slice. A perfect matching gives such weights by simply assigning one to the selected points and zero to the others. The rest of this section develops the tools needed to prove the prove the following theorem.

\begin{theorem}\label{thm:grid}
Let \(\mathcal F\) be an antichain in a Cartesian product of three chains, each of size \(n\), and suppose that \(\mathcal F\) has a fractional perfect matching. Then
\[
 |\mathcal F|\le
 \begin{cases}
  3h^2-h,&n=2h,\\
  3h^2+3h+1,&n=2h+1.
 \end{cases}
\]
For odd \(n\), the bound holds for every antichain in the product.
\end{theorem}

Throughout the rest of this section, the grid is the Cartesian product in Theorem~\ref{thm:grid}, with three chains of size \(n\) and the coordinatewise order. The lemmas below are needed to prove the even \(n\) case and the odd case will be proven easily.

We use the symmetric chain decomposition from~\cite{BTK}. In the rectangle \(\{0,\ldots,a\}\times\{0,\ldots,b\}\), take the chain from \((0,0)\) to \((0,b)\) and then to \((a,b)\), increasing one coordinate by one at each step. If points remain, they form the rectangle \(\{1,\ldots,a\}\times\{0,\ldots,b-1\}\), whose minimum and maximum ranks still sum to \(a+b\). Repeating the construction partitions the rectangle into symmetric chains. For three factors, decompose the product of the first two, then apply the rectangle construction to the product of each resulting chain with the third factor.

The endpoint ranks of a symmetric chain are equally far from the midpoint of the rank range. Since each step increases the rank by one, the chain meets each middle level exactly once.

For the below lemmas and the even case of Theorem~\ref{thm:grid}, write \(n=2h\) with \(h\ge1\) and label each chain in increasing order by \(I=\{1-h,\ldots,h\}\). The extreme ranks of \(I^3\) are \(3(1-h)\) and \(3h\), with midpoint \(3/2\). Define the lower and upper middle levels as
\[
 \begin{aligned}
  L&=\{p\in I^3\mid p_1+p_2+p_3=1\},\\
  U&=\{p\in I^3\mid p_1+p_2+p_3=2\}.
 \end{aligned}
\]

\begin{lemma}\label{lem:central-shadows}
Let \(\mathcal F\) be an antichain in \(I^3\). Partition \(\mathcal F\) into
\[
 \mathcal F_-=\{p\in\mathcal F:r(p)\le1\},
 \qquad
 \mathcal F_+=\{p\in\mathcal F:r(p)\ge2\}.
\]
Let \(Y\subseteq L\) be the upper shadow of \(\mathcal F_-\) on \(L\), and let \(Z\subseteq U\) be the lower shadow of \(\mathcal F_+\) on \(U\). Then \(Y\cup Z\) is an antichain, and
\[
 |Y|\ge|\mathcal F_-|,\qquad |Z|\ge|\mathcal F_+|.
\]
\end{lemma}
\begin{proof}
Fix a symmetric chain decomposition of \(I^3\). Each point of \(\mathcal F_-\) lies at or below the unique rank-one point on its chain, which therefore belongs to \(Y\). Each point of \(\mathcal F_+\) lies at or above the unique rank-two point on its chain, which therefore belongs to \(Z\). Distinct points of \(\mathcal F\) lie on disjoint chains, giving both size inequalities.

Each of \(Y\) and \(Z\) is an antichain because it lies in one level. If \(y\in Y\) and \(z\in Z\) were comparable, their ranks would force \(y\le z\). By the shadow definitions there would then be \(p\in\mathcal F_-\) and \(q\in\mathcal F_+\) with \(p\le y\le z\le q\), contradicting that \(\mathcal F\) is an antichain.
\end{proof}

For \(i=1,2,3\) and \(u\in I\), denote the slice at $u$ as \(S_{i,u}=\{p\in I^3\mid p_i=u\}\). For the next lemma, we fix a slice \(S_{i,u}\) and form a graph on its points that are also in \(L\cup U\) by joining distinct comparable points. If \(u\le0\), let \(A=L\cap S_{i,u}\) and \(B=U\cap S_{i,u}\), otherwise if \(u>0\), let \(A=U\cap S_{i,u}\) and \(B=L\cap S_{i,u}\). We now consider neighbours between $A$ and $B$.

\begin{lemma}\label{lem:slice-bounds}

Every proper subset \(D\) of \(A\) has at least \(|D|\) neighbours in \(B\), and every nonempty subset \(D\) of \(B\) has at least \(|D|+1\) neighbours in \(A\). The unique largest antichain among the vertices of the constructed graph is \(A\).
\end{lemma}
\begin{proof}
Without loss of generality, we may take \(i=1\). A point \(p=(u,p_2,p_3)\) in the slice has rank \(u+p_2+p_3\). The sums \(p_2+p_3\) on \(L\) and \(U\) are therefore \(1-u\) and \(2-u\), respectively. For a fixed sum \(s\), each choice of \(p_2\) determines \(p_3=s-p_2\), so the allowed values of \(p_2\) are \(I\cap\{s-h,\ldots,s+h-1\}\). This gives the counts
\[
 \begin{array}{c|cc}
  & |L\cap S_{i,u}| & |U\cap S_{i,u}|\\ \hline
  u\le0 & 2h+u & 2h+u-1\\
  u>0   & 2h-u & 2h+1-u .
 \end{array}
\]
Write \(L_a\) and \(U_a\) for the vertices in the slice with \(p_2=a\) on levels \(L\) and \(U\), respectively. The neighbours of \(U_a\) are the vertices among \(L_{a-1}\) and \(L_a\) that exist, obtained by decreasing the second or third coordinate by one, respectively. The allowed indices from the preceding calculation give consecutive vertices in the order \(\ldots,L_{a-1},U_a,L_a,U_{a+1},\ldots\). For \(u\le0\), the \(L\)-indices start one earlier than the \(U\)-indices, and both end at \(h\). For \(u>0\), both sets of indices start at \(1-h\), and the \(U\)-indices end one later. Thus the graph construction gives a single alternating path with both endpoints in \(A\).

Deleting an arbitrary vertex of \(A\) leaves up to two path segments, each with one endpoint in each level. To count neighbours on this path, consider pairing adjacent vertices, after a deletion. These pairs will give any subset of the remaining vertices on one level at least as many distinct neighbours on the other level. For a proper subset \(D\) of \(A\), delete a vertex outside \(D\). The pairs give \(|D|\) distinct neighbours of \(D\) in \(B\). For a nonempty subset \(D\) of \(B\), delete a vertex of \(A\) adjacent to a point of \(D\). That vertex and the \(|D|\) vertices paired with \(D\) give \(|D|+1\) distinct neighbours in \(A\).

An antichain meeting \(B\) in a nonempty set \(D\) must omit at least \(|D|+1\) vertices from \(A\), so it has size at most \(|A|-1\). As \(A\) lies in a single level, it is an antichain and uniquely attains size \(|A|\).
\end{proof}

For fixed \(i\), every point of \(L\) lies in exactly one slice \(S_{i,u}\). Summing the \(L\)-column of the table in Lemma~\ref{lem:slice-bounds} over \(u\in I\) gives \(|L|=\sum_{u\in I}(2h-|u|)=3h^2\). Since \(u\mapsto1-u\) reverses the labels in \(I\), the reflection \(R(p)=(1-p_1,1-p_2,1-p_3)\) is an order-reversing bijection of \(I^3\). It sends rank \(r\) to \(3-r\), so \(|U|=|L|\). For \(E\subseteq I^3\), write \(R(E)=\{R(p)\mid p\in E\}\).

In the next lemma, omitting an \(L\)-point in each slice with \(u\le0\) lets us use Lemma~\ref{lem:slice-bounds} to count at least one distinct upper neighbour per remaining \(L\)-point in that slice.

\begin{lemma}\label{lem:slice-reflection}
Let \(Y\subseteq L\) and \(Z\subseteq U\). Suppose \(Y\cup Z\) is an antichain and \(|Y|+|Z|>3h^2-h\). Then, there is a choice \((Y',Z')\) of either \((Y,Z)\) or \((R(Z),R(Y))\) for which \(Y'\) omits at least one point of \(L\) in every slice \(S_{i,u}\) with \(u\le0\).
\end{lemma}
\begin{proof}
Deonte the \emph{capacity} of a slice \(S_{i,u}\) as the maximum size of an antichain among its points in \(L\cup U\). By Lemma~\ref{lem:slice-bounds}, the capacity is the number of points in the larger of \(L\cap S_{i,u}\) and \(U\cap S_{i,u}\), and the only antichain attaining it is that entire set. Call a slice \emph{full} if its capacity is attained by \(Y\cup Z\). Then \(S_{i,u}\) is full exactly when \(L\cap S_{i,u}\subseteq Y\) for \(u\le0\), or \(U\cap S_{i,u}\subseteq Z\) for \(u>0\).

For each fixed \(i\), the \(2h\) slices \(S_{i,u}\) partition the grid. Their capacities sum to \(|L|+h=3h^2+h\), since the table in the proof of Lemma~\ref{lem:slice-bounds} shows that the capacity exceeds \(|L\cap S_{i,u}|\) by one in the \(h\) slices with \(u>0\) and equals it otherwise. For the present argument, consider all slices that fix coordinate \(i\) and suppose that none of them were full. Then, each would contribute at most its capacity minus one to \(|Y|+|Z|\), giving
\[
 |Y|+|Z|\le (3h^2+h)-2h=3h^2-h,
\]
contradicting the initial assumption, and thus there is at least one full slice in each coordinate.

We claim that two full slices \(S_{i,u}\) and \(S_{j,v}\) with \(u\le0<v\) implies that $i=j$. Indeed, if \(i\ne j\), fix coordinates \(i,j\) at \(u,v\) in two points \(p,q\) and give their remaining coordinate the values \(1-u-v\) and \(2-u-v\), respectively. Both values are in \(I\) because \(2-h\le u+v\le h\). The resulting points satisfy \(p\in L\cap S_{i,u}\subseteq Y\) and \(q\in U\cap S_{j,v}\subseteq Z\) by fullness. They agree in two coordinates, and \(q\) is one higher in the third, so \(p<q\), contradicting the antichain condition.

Next, suppose both choices of pairs \((Y,Z)\) or \((R(Z),R(Y))\) fail the lemma conclusion. Then \(L\cap S_{i,u}\subseteq Y\) and \(L\cap S_{j,w}\subseteq R(Z)\) for some slices with \(u,w\le0\). Then, applying \(R\) to the second inclusion gives \(U\cap S_{j,1-w}\subseteq Z\). As \(1-w>0\), the original selection fills one slice at a nonpositive value and one at a positive value. By the earlier claim, these two slices must fix the same coordinate. A full slice in any other coordinate direction would select the opposite level to one of them, which is impossible by our current supposition. This contradicts the existence of a full slice in each coordinate, and therefore, there is at least one choice of pair meets the requirements of the lemma.
\end{proof}

For the next few lemmas we will need a graph construction where, for any \(Y\subseteq L\), use the vertex set \(Y\) and an edge between distinct points that share an upper neighbour in \(U\). We shall refer to this as the \(Y\)-graph. Distinct connected components of the \(Y\)-graph have disjoint upper shadows, since a common upper neighbour would give an edge between the components. Also, define the {\em faces} as the slice at the largest values \(S_{i,h}=\{p\in I^3\mid p_i=h\}\) for \(i=1,2,3\).

\begin{lemma}\label{lem:component-shadow}
Let \(Y\subseteq L\) omit at least one point of \(L\) in every slice \(S_{i,u}\) with \(u\le0\). Then every component \(C\) of the \(Y\)-graph has \(|\partial C|\ge|C|\). If \(C\) meets at least two faces, then \(|\partial C|\ge|C|+h\).
\end{lemma}
\begin{proof}
Fix a component \(C\) and a coordinate \(i\). For each slice \(S_{i,u}\), let \(D=C\cap S_{i,u}\) and consider only upper neighbours of \(D\) that are also in the slice. When \(u\le0\), \(D\) is a proper subset of \(L\cap S_{i,u}\), so Lemma~\ref{lem:slice-bounds} gives at least \(|D|\) such neighbours. When \(u>0\) and \(D\ne\varnothing\), \(D\) is a nonempty subset of the smaller level, so the lemma gives at least \(|D|+1\) neighbours. These sets of neighbours are disjoint across different slices and all lie in \(\partial C\). Hence \(|\partial C|-|C|\) is at least the number of positive values attained by coordinate \(i\) on \(C\).

Suppose \(C\) meets the faces \(S_{i,h}\) and \(S_{j,h}\) for \(i\ne j\). For \(p\in C\cap S_{i,h}\), the two coordinates other than \(p_i\) sum to \(1-h\) and each is at least \(1-h\). Thus \(p_j\le0\). Adjacent points of \(C\) each lie one unit step below a common upper neighbour, so their \(j\)-coordinates differ by at most one. A path in \(C\) from \(p\) to \(S_{j,h}\) must therefore visit each of the values \(1,\ldots,h\) in coordinate \(j\). Thus \(C\) meets the slices \(S_{j,1},\ldots,S_{j,h}\). Each contributes at least one extra upper neighbour in the slice count, so \(|\partial C|-|C|\ge h\).
\end{proof}

We can now strengthen the conclusion of Lemma~\ref{lem:slice-reflection} by bounding the number of faces each component meets.

\begin{corollary}\label{cor:lower-components}
Let \(Y\subseteq L\) and \(Z\subseteq U\). Suppose \(Y\cup Z\) is an antichain and
\[
 |Y|+|Z|>3h^2-h.
\]
There is a choice \((Y',Z')\) of either \((Y,Z)\) or \((R(Z),R(Y))\) such that every connected component of \(Y'\) meets at most one face.
\end{corollary}
\begin{proof}
Use Lemma~\ref{lem:slice-reflection} to choose \((Y',Z')\) so that \(Y'\) omits a point of \(L\) in every slice \(S_{i,u}\) with \(u\le0\). The union \(Y'\cup Z'\) is an antichain of the same size as the reflection \(Y\cup Z\). Each point of \(\partial Y'\) lies above a point of \(Y'\), so the antichain condition gives \(\partial Y'\cap Z'=\varnothing\). Summing the disjoint upper shadows of the components \(C\) of \(Y'\) gives
\[
 \sum_C (|\partial C|-|C|)
 =|\partial Y'|-|Y'|
 \le 3h^2-|Z'|-|Y'|<h.
\]
By Lemma~\ref{lem:component-shadow}, every summand is nonnegative and a component meeting two faces would contribute at least \(h\). Thus each component meets at most one face.
\end{proof}

For the next two lemmas, we again use the \(Y\)-graph defined before Lemma~\ref{lem:component-shadow}.

\begin{lemma}\label{lem:point-shadow}
Let \(p\in I^3\) have rank at most \(1\), and let \(Y_p\) be the upper shadow of \(p\) on \(L\). Then \(Y_p\) is nonempty and the \(Y_p\)-graph is connected. If \(Y_p\) meets neither of the faces \(S_{i,h}\) nor \(S_{j,h}\) for \(i\neq j\), then every distribution of \(2-r(p)\) unit increments between coordinates \(i\) and \(j\) of \(p\) gives a point of \(\partial Y_p\).
\end{lemma}
\begin{proof}
Denote \(d=1-r(p)\). By definition, there is room for \(3h-r(p)\ge d\) unit increments across the coordinates of \(p\), so \(d\) increments give a point of rank \(1\) that is equal to or above \(p\). Thus \(Y_p\) is nonempty.

To show connectivity, we describe a path between any distinct \(q,t\in Y_p\). Choose coordinates \(a,b\) with \(q_a>t_a\) and \(q_b<t_b\), which exist because the ranks of \(q\) and \(t\) are equal. Increasing \(q_b\) by one gives a point \(w\in U\). Then decreasing \(w_a\) by one gives a rank-one point \(q'\) whose changed coordinates lie between those of \(q\) and \(t\). Thus \(q'\) belongs to the grid and is at or above \(p\), so \(q'\in Y_p\). The points \(q,q'\) are adjacent because they share the upper neighbour \(w\). Repeating these moves eventually gives a path to \(t\).

Suppose now that \(Y_p\) meets neither \(S_{i,h}\) nor \(S_{j,h}\). If \(h-p_i\le d\), we could add \(h-p_i\) increments to coordinate \(i\) and place the remaining increments on the other coordinates, since the total room for increments is at least \(d\). The resulting point of \(Y_p\) would lie on \(S_{i,h}\). Thus \(h-p_i>d\), and the same argument gives \(h-p_j>d\). Therefore, both coordinates have room for \(d+1=2-r(p)\) increments. Any distribution of these increments between \(i\) and \(j\) gives a grid point \(q\) of rank \(2\). Undoing one of the added increments gives a point of rank \(1\) still at or above \(p\), hence a point of \(Y_p\). Since \(q\) is one unit step above that point, it belongs to \(\partial Y_p\).
\end{proof}

\begin{lemma}\label{lem:shadow-growth}
Let \(\mathcal A\) be an antichain of points of rank at most \(1\) in \(I^3\), and let \(Y\) be its upper shadow on \(L\). Suppose each connected component of the \(Y\)-graph meets at most one face. Consider any assignment of nonnegative weights \(\omega_p\) on \(\mathcal A\) such that \(\sum_{p\in\mathcal A\cap S_{i,u}}\omega_p\le1\) for every slice \(S_{i,u}\). Then,
\[
 |\partial Y|-|\mathcal A|
 \ge \sum_{p\in\mathcal A}\omega_p(2-r(p)).
\]
\end{lemma}

\begin{proof}
To bound \(|\partial Y|\) from below, we aim to count the upper neighbours of each component of the \(Y\)-graph one slice at a time. For each \(p\in\mathcal A\), let \(Y_p\) be its upper shadow on \(L\). By Lemma~\ref{lem:point-shadow}, \(Y_p\) is nonempty and connected, so it lies in a unique component of the \(Y\)-graph. For each component \(C\), put \(\mathcal A_C=\{p\in\mathcal A\mid Y_p\subseteq C\}\).

Fix a component \(C\) and the two faces \(S_{i,h},S_{j,h}\) that it misses by assumption. Let \(k\) be the remaining coordinate index and put \(\mathcal A_{C,v}=\mathcal A_C\cap S_{k,v}\) for \(v\in I\). To reach rank \(2\) from \(p\in\mathcal A_{C,v}\) while staying in \(S_{k,v}\), add exactly \(2-r(p)\) unit increments in coordinates \(i\) and \(j\). Since \(Y_p\subseteq C\) misses both faces, Lemma~\ref{lem:point-shadow} ensures that every split of these increments gives a point of \(\partial C\cap S_{k,v}\).

Fix \(v\) with \(\mathcal A_{C,v}\ne\varnothing\), and choose \(p^\ast\in\mathcal A_{C,v}\) of minimum rank. For \(p^\ast\), the possible number of increments to add to coordinate \(i\) ranges from \(0\) to \(2-r(p^\ast)\), with the remaining increments in coordinate \(j\). There are \(3-r(p^\ast)\) different ways to do this and they produce points with distinct \(i\)-coordinates, all at or above \(p^\ast\).

For each other \(p\in\mathcal A_{C,v}\), exactly one of \(p_i<p^\ast_i\) and \(p_j<p^\ast_j\) holds, since \(p\) and \(p^\ast\) are incomparable and have the same \(k\)-coordinate. If \(p_i<p^\ast_i\), add all \(2-r(p)\) increments to coordinate \(j\). If \(p_j<p^\ast_j\), add them all to coordinate \(i\). In either case the resulting neighbour retains a coordinate smaller than the corresponding coordinate of \(p^\ast\), so it lies outside of the points obtained from the \(p^\ast\) process.

The neighbours in the first case have distinct \(i\)-coordinates, since two points of \(\mathcal A_{C,v}\) agreeing in coordinate \(i\) would be comparable. The neighbours in the second case have distinct \(j\)-coordinates for the same reason. A neighbour obtained in both cases would have the same \(k\)-coordinate as \(p^\ast\) and smaller \(i\)- and \(j\)-coordinates. Its rank would then be less than \(r(p^\ast)\le1\), which is impossible in \(U\).

We have counted \(3-r(p^\ast)\) points from \(p^\ast\) and one from each other point in \(\mathcal A_{C,v}\). Since the nonnegative weights on \(\mathcal A_{C,v}\) sum to at most one, we obtain
\[
 \begin{aligned}
  |\partial C\cap S_{k,v}|-|\mathcal A_{C,v}|
  &\ge 2-r(p^\ast)\\
  &=\max_{p\in\mathcal A_{C,v}}(2-r(p))\\
  &\ge \sum_{p\in\mathcal A_{C,v}}\omega_p(2-r(p)).
 \end{aligned}
\]

For the fixed component \(C\) and its chosen coordinate \(k\), sum the bound on \(|\partial C\cap S_{k,v}|-|\mathcal A_{C,v}|\) over the slices \(S_{k,v}\) with \(\mathcal A_{C,v}\ne\varnothing\). The sets \(\mathcal A_{C,v}\) partition \(\mathcal A_C\), and the sets \(\partial C\cap S_{k,v}\) are disjoint subsets of \(\partial C\). Thus
\[
 |\partial C|-|\mathcal A_C|
 \ge \sum_{p\in\mathcal A_C}\omega_p(2-r(p)).
\]

Sum this inequality over the connected components \(C\) of the graph on \(Y\). Each \(p\in\mathcal A\) belongs to the unique \(\mathcal A_C\) with \(Y_p\subseteq C\), and the disjoint upper shadows \(\partial C\) cover \(\partial Y\). We finally get
\[
 |\partial Y|-|\mathcal A|
 \ge \sum_{p\in\mathcal A}\omega_p(2-r(p)).
\]
\end{proof}

\subsection{Proof of Theorem~\ref{thm:grid}}

\begin{proof}
For \(n=2h+1\), label each chain in increasing order by \(J=\{-h,\ldots,h\}\), so the product is the grid \(J^3\).

The extreme ranks in \(J^3\) are \(-3h\) and \(3h\). A symmetric chain contains exactly one rank-zero point. A symmetric chain decomposition thus has as many chains as there are rank-zero points. Since \(\mathcal F\) meets each chain of a decomposition at most once, the number of rank-zero points bounds \(|\mathcal F|\).

For a pair \((p_1,p_2)\in J^2\), the only third coordinate that gives rank zero is \(p_3=-p_1-p_2\), when this coordinate is also in \(J\), or equivalently when \(|p_1+p_2|\le h\). For fixed \(p_1=u\), the allowed integer values of \(p_2\) lie in both \([-h,h]\) and \([-h-u,h-u]\). Their intersection is \([-h,h-u]\) when \(u\ge0\) and \([-h-u,h]\) when \(u<0\). In either case it contains \(2h+1-|u|\) integers. Summing over the first coordinate gives the odd bound
\[
 |\mathcal F|\le \sum_{u=-h}^{h}(2h+1-|u|)
 =(2h+1)^2-2\sum_{u=1}^{h}u
 =3h^2+3h+1.
\]

For \(n=2h\), use the grid \(I^3\) with \(I=\{1-h,\ldots,h\}\). Suppose \(|\mathcal F|>3h^2-h\). Fix the weights \(\omega_p\ge0\) of a fractional perfect matching on \(\mathcal F\), so \(\sum_{p\in\mathcal F\cap S_{i,u}}\omega_p=1\) in every slice \(S_{i,u}\).

Let \(\mathcal F_-\) consist of the points of \(\mathcal F\) of rank at most \(1\), and \(\mathcal F_+\) of the points of rank at least \(2\). Let \(Y\) be the upper shadow of \(\mathcal F_-\) on \(L\), and \(Z\) the lower shadow of \(\mathcal F_+\) on \(U\). By Lemma~\ref{lem:central-shadows}, \(Y\cup Z\) is an antichain and \(|Y|\ge|\mathcal F_-|\), \(|Z|\ge|\mathcal F_+|\) and being a partition \(|Y|+|Z|\ge|\mathcal F|>3h^2-h\).

Corollary~\ref{cor:lower-components} lets us choose between \((Y,Z)\) and \((R(Z),R(Y))\) so that every component of the corresponding \(Y\)-graph meets at most one face. If we choose the reflected pair, give \(R(p)\) in \(R(\mathcal F)\) the weight \(\omega_p\). Also, the reflection maps \(\mathcal F\cap S_{i,u}\) onto \(R(\mathcal F)\cap S_{i,1-u}\), so each reflected slice has total weight one. The rank \(r(R(p))=3-r(p)\) makes \(R(\mathcal F_+)\) rank at most \(1\), and \(R(\mathcal F_-)\) rank at least \(2\). By order reversal, \(R(Z)\) is the upper shadow of \(R(\mathcal F_+)\) on \(L\), and \(R(Y)\) is the lower shadow of \(R(\mathcal F_-)\) on \(U\). We now use the appropriately selected \(\mathcal F\), \(\mathcal F_-,\mathcal F_+\), \(Y,Z\), and \(\omega_p\).

Since \(Y\cup Z\) is an antichain, no point of \(Z\) lies above a point of \(Y\). Thus \(\partial Y\) and \(Z\) are disjoint subsets of \(U\), giving \(3h^2=|U|\ge|\partial Y|+|Z|\ge|\partial Y|+|\mathcal F_+|\).

Each component of the chosen \(Y\)-graph meets at most one face by Corollary~\ref{cor:lower-components}. Restricting the nonnegative weights to \(\mathcal F_-\) leaves total weight at most one in each slice, so Lemma~\ref{lem:shadow-growth} applies to \(\mathcal F_-\). Since \(r(p)\ge2\) on \(\mathcal F_+\), including those terms can only decrease the sum. Hence
\begin{equation}\label{eq:even-grid-bound}
 \begin{aligned}
  3h^2-|\mathcal F| &\ge |\partial Y|-|\mathcal F_-|\\
  &\ge \sum_{p\in\mathcal F_-}\omega_p(2-r(p))\\
  &\ge \sum_{p\in\mathcal F}\omega_p(2-r(p)).
 \end{aligned}
\end{equation}

For a fixed \(i\), each slice \(S_{i,u}\) has weight one and contributes \(u\) to \(\sum_{p\in\mathcal F}\omega_p p_i\). Pair each nonpositive label \(u\in I\) with \(1-u\). This gives \(h\) pairs, each of sum \(1\). Thus \(\sum_{p\in\mathcal F}\omega_p=2h\) and \(\sum_{p\in\mathcal F}\omega_p p_i=\sum_{u\in I}u=h\). The last sum in \eqref{eq:even-grid-bound} is therefore
\[
 2\sum_{p\in\mathcal F}\omega_p
 -\sum_{i=1}^3\sum_{p\in\mathcal F}\omega_p p_i
 =2(2h)-3h=h.
\]
Thus \(3h^2-|\mathcal F|\ge h\), contradicting the initial assumption that \(|\mathcal F|>3h^2-h\).
\end{proof}

\section{Extremal configurations}\label{sec:sharpness}
\begin{proposition}\label{prop:construction}
For every $n\ge1$ there are three real $n$-element sets whose zero-sum support has cardinality $F(n)$ and contains a perfect matching.
\end{proposition}
\begin{proof}
For $n=2h+1$, take $U=V=W=\{-h,\ldots,h\}$. For each $s\in\{-h,\ldots,h\}$ there are $2h+1-|s|$ choices of $(u,v)$ with $u+v=s$, and each gives one triple with $w=-s$. The total is
\[
 (2h+1)^2-h(h+1)=3h^2+3h+1.
\]
An explicit perfect matching is given by the triples
\[
 \begin{cases}
  (x,x+h,-2x-h),&-h\le x\le 0,\\
  (x,x-h-1,h+1-2x),&1\le x\le h,
 \end{cases}
 \qquad x\in\Z .
\]
Each element of each coordinate set is therefore used once, and all triples sum to zero.

For $n=2h$, start with the above construction at order $2h+1$. Remove $-h$ from $U$, $0$ from $V$ and $h$ from $W$. This deletes just the triple $(-h,0,h)$ from the perfect matching, leaving a perfect matching on the smaller sets. In the original zero-sum support, the sets of triples with $u=-h$, $v=0$ and $w=h$ contain $h+1$, $2h+1$ and $h+1$ triples, respectively. Any two of these sets intersect in the single triple $(-h,0,h)$, which belongs to all three. Inclusion--exclusion gives $4h+1$ deleted triples and leaves $3h^2-h$ triples in the zero-sum support of the smaller sets.
\end{proof}

\section{Proof of Theorem ~\ref{thm:geometric}}\label{sec:final}
\begin{proof} Proposition~\ref{prop:reduction} injects the candidates of any admissible configuration into a zero-sum support with a perfect matching. Replacing each coordinate value by its position in its ordered set converts the zero-sum support into an antichain in \([n]^3\), since the original triples all have sum zero. The perfect matching gives a fractional perfect matching on this antichain, so Theorem~\ref{thm:grid} bounds the number of candidates by \(F(n)\).

 For any fixed noncollinear receiver positions, proposition~\ref{prop:construction} supplies a zero-sum support of cardinality \(F(n)\) with a perfect matching. Proposition~\ref{prop:realisation} then realises this support by targets strictly inside the receiver triangle. This gives \(f_{\mathrm{ray}}(3,n)=F(n)\). At each receiver, the measured rays lie within the angle at its vertex, which is less than \(180^\circ\).
\end{proof}

\section{Conclusion}
For use in applications, our results confirm that changing the shape of a fixed noncollinear receiver triangle leaves the worst-case ghost count the same if target locations may vary throughout the triangle and all receivers observe the targets. Various additional constraints could be considered such as fixed fields of view or restricted target regions (road lanes) and these change the set of admissible target placements.

\section*{Acknowledgment}
Alex Newcombe used OpenAI Codex for editorial assistance and \LaTeX\ preparation of this version.

\end{document}